\documentclass{amsart}

\usepackage{amsmath,amsthm,amssymb,amsfonts}
\usepackage{tikz,tikz-cd,extarrows}
\usepackage{enumitem,soul,xcolor,scalerel}
\usepackage{parskip,comment}
\usepackage{fix-cm}

\usepackage{varioref}
\usepackage{hyperref}
\hypersetup{
	colorlinks = true,
	linkcolor = teal,
	citecolor = olive
	}
\usepackage[nameinlink]{cleveref}

\usepackage[margin = 1in]{geometry}

\allowdisplaybreaks

\usepackage[sc,osf]{mathpazo}
\usepackage[mathscr]{euscript}

\DeclareMathSizes{10}{10}{6}{4}

\newsavebox{\pullback}
	\sbox\pullback{
	\begin{tikzpicture}
		\draw[cap = round] (0,0) -- (0.8ex,0ex);
		\draw[cap = round] (0.8ex,0ex) -- (0.8ex,0.8ex);
	\end{tikzpicture}
	}
\newcommand{\pbarrow}{\arrow[dr, phantom, "\usebox\pullback", very near start, color=black]}

\newsavebox{\pushout}
	\sbox\pushout{
	\begin{tikzpicture}
		\draw[cap = round] (0,0) -- (0ex,0.8ex);
		\draw[cap = round] (0ex,0.8ex) -- (0.8ex,0.8ex);
	\end{tikzpicture}
	}
\newcommand{\poarrow}{\arrow[dr, phantom, "\usebox\pushout", very near end, color=black]}
\newcommand{\pooarrow}{\arrow[drr, phantom, "\usebox\pushout", very near end, color=black]}

\newsavebox{\downpushout}
	\sbox\downpushout{\rotatebox{-45}{
	\begin{tikzpicture}
		\draw[cap = round] (0,0) -- (0ex,0.8ex);
		\draw[cap = round] (0ex,0.8ex) -- (0.8ex,0.8ex);
	\end{tikzpicture}
	}}

\newsavebox{\uppushout}
	\sbox\uppushout{\rotatebox{135}{
	\begin{tikzpicture}
		\draw[cap = round] (0,0) -- (0ex,0.8ex);
		\draw[cap = round] (0ex,0.8ex) -- (0.8ex,0.8ex);
	\end{tikzpicture}
	}}

\tikzcdset{sstyle/.style={nodes = {inner sep=2pt}, column sep = small, row sep = small}} 
\tikzcdset{tstyle/.style={nodes = {inner sep=2pt}, column sep = tiny, row sep = tiny}} 
\tikzset{Rightarrow/.style={double equal sign distance,>={Implies},->}, triple/.style={-,preaction={draw,Rightarrow}}}

\ExplSyntaxOn
\clist_map_inline:nn {A, B, C, D, E, F, G, H, I, J, K, L, M, N, O, P, Q, R, S, T, U, V, W, X, Y, Z}
  {\expandafter\newcommand\csname b#1\endcsname {\mathbf{#1}}}
\clist_map_inline:nn {A, B, C, D, E, F, G, H, I, J, K, L, M, N, O, P, Q, R, S, T, U, V, W, X, Y, Z}
  {\expandafter\newcommand\csname s#1\endcsname {\mathscr{#1}}}
\clist_map_inline:nn {A, B, C, D, E, F, G, H, I, J, K, L, M, N, O, P, Q, R, S, T, U, V, W, X, Y, Z}
  {\expandafter\newcommand\csname c#1\endcsname {\mathcal{#1}}}
\clist_map_inline:nn {A, B, C, D, E, F, G, H, I, J, K, L, M, N, O, P, Q, R, S, T, U, V, W, X, Y, Z}
  {\expandafter\newcommand\csname f#1\endcsname {\mathfrak{#1}}}
\clist_map_inline:nn {A, B, C, D, E, F, G, H, I, J, K, L, M, N, O, P, Q, R, S, T, U, V, W, X, Y, Z}
  {\expandafter\newcommand\csname bb#1\endcsname {\mathbb{#1}}}
\clist_map_inline:nn {A, B, C, D, E, F, G, H, I, J, K, L, M, N, O, P, Q, R, S, T, U, V, W, X, Y, Z}
  {\expandafter\newcommand\csname ss#1\endcsname {\mathsf{#1}}}
\ExplSyntaxOff

\newcommand{\mb}[1]{\mathbf{#1}}

\newcommand{\mbb}[1]{\mathbb{#1}}
\newcommand{\mss}[1]{\mathsf{#1}}
\newcommand{\mrm}[1]{\mathrm{#1}}

\newcommand{\bDelta}{\mb{\Delta}}

\newcommand{\bSigma}{\mb{\Sigma}}

\newcommand{\vphi}{\varphi}

\newcommand{\Cat}{\mss{Cat}}
\newcommand{\Spc}{\mss{Spc}}

\newcommand{\CAT}{\mss{CoAdTr}}

\newcommand{\Fun}{\mss{Fun}}

\newcommand{\Map}{\mss{Map}}
\newcommand{\Mor}{\mss{Mor}}

\newcommand{\Cospan}{\mss{Cospan}}

\newcommand{\Tw}{\mss{Tw}}
\newcommand{\id}{\mrm{id}}

\DeclareMathOperator*{\colim}{\mss{colim}}

\let\lim\relax
\DeclareMathOperator*{\lim}{\mss{lim}}

\newcommand{\Seg}{\mrm{Seg}}

\newcommand{\opp}{\mrm{op}}

\newcommand{\sub}{\subseteq}
\newcommand{\lrnorm}[1]{\lvert #1 \rvert}

\newcommand{\lrfloor}[1]{\lfloor #1 \rfloor}

\newcommand{\xlra}[1]{\xlongrightarrow{#1}}
\newcommand{\xlla}[1]{\xlongleftarrow{#1}}

\newcommand{\utimes}[1]{\underset{#1}{\times}}
\newcommand{\usqcup}[1]{\underset{#1}{\sqcup}}

\makeatletter
\newcommand{\doublewidetilde}[1]{{%
  \mathpalette\double@widetilde{#1}%
}}
\newcommand{\double@widetilde}[2]{%
  \sbox\z@{$\m@th#1\widetilde{#2}$}%
  \ht\z@=.9\ht\z@
  \widetilde{\box\z@}%
}
\makeatother

\newcommand{\red}[1]{{\color{red} #1}}
\newcommand{\blue}[1]{{\color{blue} #1}}
\newcommand{\green}[1]{{\color{green} #1}}
\newcommand{\pink}[1]{{\color{pink} #1}}
\newcommand{\yellow}[1]{{\color{yellow} #1}}

\theoremstyle{definition}

\newtheorem{dfn}{Definition}[section]
\Crefname{dfn}{Definition}{Definitions}

\newtheorem{rmk}[dfn]{Remark}
\Crefname{rmk}{Remark}{Remark}

\Crefname{exm}{Example}{Examples}

\newcounter{mainthms}

\theoremstyle{plain}
\newtheorem{mainthm}[mainthms]{Theorem}
\Crefname{mainthm}{Theorem}{Theorems}

\theoremstyle{plain}

\newtheorem{fct}[dfn]{Fact}
\Crefname{fct}{Fact}{Facts}

\newtheorem{prp}[dfn]{Proposition}
\Crefname{prp}{Proposition}{Propositions}

\Crefname{lmm}{Lemma}{Lemmas}

\newtheorem{thm}[dfn]{Theorem}
\Crefname{thm}{Theorem}{Theorems}

\newtheorem{crl}[dfn]{Corollary}
\Crefname{crl}{Corollary}{Corollary}

\AtBeginEnvironment{rmk}{%
  \pushQED{\qed}%
}
\AtEndEnvironment{rmk}{\popQED}

\AtBeginEnvironment{exm}{%
  \pushQED{\qed}%
}
\AtEndEnvironment{exm}{\popQED}

\AtBeginEnvironment{dfn}{%
  \pushQED{\qed}%
}
\AtEndEnvironment{dfn}{\popQED}

\AtBeginEnvironment{ntn}{%
  \pushQED{\qed}%
}
\AtEndEnvironment{ntn}{\popQED}

\title{Some equivalent characterizations of the twisted arrow category}

\author{Lorenzo Riva}
\address{Center of Mathematical Sciences and Applications, Harvard University, Cambridge, USA}
\email{lorenzo@cmsa.fas.harvard.edu}

\date{\today}

\begin{document}

\begin{abstract}
	We provide two new descriptions of the twisted arrow category $\Tw(\sC)$ of a category $\sC$. As an application, we give a simplified proof of the fact that $\sC$ can be recovered as a full subcategory of $\Cospan(\Tw(\sC))$, the category of (distinguished) cospans in its twisted arrow category.
\end{abstract}

\maketitle

\setcounter{tocdepth}{1}
\tableofcontents

\section{Introduction} \label{sec:intro}

In this short paper we prove a few properties of the twisted arrow category construction.

\begin{mainthm} \label{thm:A}
	Let $\sC$ be a category. Then we have natural equivalences
	\begin{equation*}
		\Tw(\sC) \simeq \sM_\sC \simeq \flat(\sC) \simeq \colim_{([n], x) \in \widehat{\sC}} \bSigma^n,
	\end{equation*}
	of categories (i.e. the corresponding functors $\Cat \to \Cat$ are equivalent) where
	\begin{enumerate}
		\item $\Tw(\sC)$ is the twisted arrow category of $\sC$: its objects are the arrows of $\sC$ and its morphisms are factorizations of one arrow into another (see \Cref{dfn:twisted-arrow});
		\item $\sM_\sC$ is the total category of the left fibration classifying the mapping space functor $\Map_\sC : \sC^\opp \times \sC \to \Spc$ (see \Cref{fct:twisted-arrow-is-unstraightening});
		\item $\flat(\sC)$ is defined to be $\widehat{\sC}[A_\sC^{-1}]$, where $\pi : \widehat{\sC} \to \bDelta$ is the right fibration classifying the complete Segal space corresponding to $\sC$ and $A_\sC$ is the space of morphisms of $\widehat{\sC}$ that $\pi$ sends to active morphism in $\bDelta$ (see \Cref{thm:twisted-arrow-is-flattening});
		\item the colimit is that of the functor $\bSigma^\bullet \circ \pi : \widehat{\sC} \to \bDelta \to \Cat$, defined by $([n], x) \mapsto \bSigma^n$, where $\bSigma^n$ is the free cospan of height $n$ (see \Cref{dfn:cospan}, \Cref{thm:twisted-arrow-is-colimit-of-cospans}).
	\end{enumerate}
\end{mainthm}

Another context in which cospans arise is that of a coadjoint triple (see \Cref{dfn:coadjoint-triple}), which is the data of a category $\sA$ and a collection of ``distinguished'' cospans which satisfy a certain closure property in terms of pushouts. From one such coadjoint triple we can form the category $\Cospan(\sA)$, whose objects are those of $\sA$ and whose morphisms are precisely the distinguished cospans, with composition given by taking pushouts. The cospan construction provides a functor $\Cospan : \CAT \to \Cat$ from the category of adjoint triples. 

One of the equivalences in \Cref{thm:A} tells us that $\Tw(\sC)$ is freely built from cospans (of different heights), one for each tuple of composable morphisms of $\sC$. We use this property to give a quick new proof of an adjunction between the twisted arrow category construction and the cospan construction (see \cite[Appendix B.9]{Raskin2019} and \cite[Theorem A]{HHLN2023}).
\begin{mainthm} \label{thm:B}
	The functor $\Tw : \Cat \to \Cat$ lifts to a functor $\Tw : \Cat \to \CAT$. There is an adjunction $\Tw : \Cat \rightleftarrows \CAT : \Cospan$ and the unit map $\sC \to \Cospan(\Tw(\sC))$ is fully faithful.
\end{mainthm}
In particular, every category is a full subcategory of a category of cospans. Moreover, since $\Tw$ preserves finite products, the adjunction can be lifted to an adjunction between $\mbb{E}_k$-monoidal category and $\mbb{E}_k$-monoidal coadjoint triples (these are $\mbb{E}_k$-monoidal categories equipped with distinguished cospans that are closed under the $\mbb{E}_k$-monoidal product) for any $1 \leq k \leq \infty$, and so monoidal categories can also be recovered as full subcategories of monoidal categories of cospans.

\subsection{Motivation and future work}

My original intent was to prove a version of \Cref{thm:A} and \Cref{thm:B} for $n$-categories $\sC$. For \Cref{thm:A}, the construction (i) of a ``twisted $n$-morphism category'' $\Tw_n(\sC)$ should go as follows:
\begin{itemize}
	\item the objects of $\Tw_n(\sC)$ are given by $\lrfloor{\alpha}$, where $\alpha$ ranges over the $n$-morphisms of $\sC$;
	\item a morphism $f : \lrfloor{\alpha} \to \lrfloor{\beta}$ in $\Tw_n(\sC)$ is given by a factorization
	\begin{equation*}
		f : \beta \simeq \delta_n \circ_n (\delta_{n-1} \circ_{n-1} \dotsb \circ_2 (\delta_1 \circ_1 \alpha \circ_1 \gamma_1) \circ_2 \dotsb \circ_{n-1} \gamma_{n-1}) \circ_n \gamma_n
	\end{equation*}
	of $\beta$ using starting from $\alpha$ by attaching pairs of $n$-morphisms in the $i$th direction in order for each $i = 1, \dotsc, n$;
	\item the composition of morphisms is inherited from that of $\sC$ with appropriate uses of the interchange formula.
\end{itemize}
The construction (iii) is also quite easy to generalize: $\sC$ corresponds to some complete $n$-fold Segal space $\bDelta^{n,\opp} \to \Spc$ and hence to a right fibration $\widehat{\sC} \to \bDelta^n$, and so $\flat_n(\sC)$ can be taken to be the localization of $\widehat{\sC}$ at the morphisms that are active coordinatewise.

In this more general framework, the equivalence (iii) $\simeq$ (iv) still holds but the equivalence (i) $\simeq$ (iii) does not; it's still unclear to me where (ii) fits in this story. A manuscript with an incorrect argument of an equivalence (i) $\simeq$ (iii), together with all of the context behind the project and a bunch of other possibly interesting intermediary results, can be found on \href{https://arxiv.org/abs/2610.24473}{this arXiv page}.

I am still of the opinion that $\Tw_n(\sC)$, as defined above, is the correct generalization, since a result like \Cref{prp:pushout-is-composition-again} holds with a very similar proof. The universal property of $\Tw_n(\sC)$ should involve some generalized cospans which are strictly different from the usual iterated cospans of \cite{Haugseng2018}; straightening out this difference and finding the appropriate universal property is the subject of ongoing work.

\subsection{Setting and notation}

The paper is written in the model-independent language of $\infty$-categories and we drop all ``$\infty$''s to conform to the current literature. I use $\Spc$ and $\Cat$ to denote the large categories of small groupoids (also called spaces) and small categories; there is a a fully faithful functor $\Spc \hookrightarrow \Cat$ whose left adjoint $\lrnorm{-}$ is the classifying space construction and whose right adjoint $(-)^\simeq$ computes the core. I use $\Fun(-,-)$ for the category of functors and natural transformations, $\Map(-,-)$ for the space of functors (the core of $\Fun(-,-)$), $\Map_\sC(-,-)$ for the mapping space functor of a category $\sC$, and $\Mor(\sC) := \Map([1], \sC)$ for the space of morphisms of $\sC$. 

The simplicial category $\bDelta$ has finite non-empty linearly ordered sets $[n] := \{ 0 < 1 < \dotsb < n \}$ as objects and nondecreasing maps $[\vphi]$ as morphisms. A morphism in $\bDelta$ is called inert if it is the inclusion of a subinterval and active if it preserves the extremal elements.

I freely use the cartesian and cocartesian straightening-unstraightening equivalences as well as the equivalence $\Cat \simeq \Fun^{\Seg, \mrm{cmp}}(\bDelta^\opp, \Spc)$ between categories and complete Segal spaces. Proofs of these facts abound in various models of categories (all of which are suitably equivalent, see \cite{BSP2021}), and purely synthetic proofs appear in ongoing work of Cnossen-Cisinski-Walde (\href{https://animarium.org/synthetic-category-theory/}{available here}).

\subsection{Acknowledgements}

I am deeply grateful to Euna Park for spotting a counterexample to one of the theorems in the original manuscript, as well as a mistake in the proof of a technical lemma on which the theorem relied. I am also thankful to Claudia Scheimbauer and Dan Freed for helpful discussions on the current and the previous manuscript.

I am generously supported by the Simons Foundation on Global Categorical Symmetries (SFI-MPS-GCS-00008528-09) and the Center of Mathematical Sciences and Applications at Harvard University.

No LLM tools were used in any part of the project, including the research phase and the preparation of this manuscript. All mistakes are my own.

\section{Four recipes for twisted arrows} \label{sec:four-recipes}

We fix a category $\sC$ for the the rest of the paper.

\subsection{The twisted arrow category via simplicial subdivision} \label{sec:first-recipe}

Recall that there is a functor $\epsilon : \bDelta \to \bDelta$, called \emph{edgewise subdivision}, which is defined by $\epsilon([n]) := [n]^\opp \star [n]$,  where $\star$ denotes the join operation on simplicial sets. If $[\vphi] : [m] \to [n]$ is a morphism in $\bDelta$ then, after performing the relabelling
\begin{equation*}
	[k]^\opp \star [k] \simeq \{ k' < (k-1)' < \dotsb < 1' < 0' < 0 < 1 < \dotsb < k-1 < k \} \simeq [2k+1]
\end{equation*}
for any $[k] \in \bDelta$, the morphism $\epsilon([\vphi]) : \epsilon([m]) \to \epsilon([n])$ is given by
\begin{equation} \label{eqn:epsilon-on-morphisms}
	\epsilon([\vphi])(x) = 
	\begin{cases}
		\vphi(i)' & x = i', \\
		\vphi(i) & x = i.
	\end{cases}
\end{equation}

By \cite[Proposition A.2.3, (i) and (iii)]{HMS2022}, if $X$ is a complete Segal space then so is $X \circ \epsilon^\opp$. Therefore the functor $(\epsilon^\opp)^\ast : \Fun(\bDelta^\opp, \Spc) \to \Fun(\bDelta^\opp, \Spc)$ restricts to a functor $\Cat \to \Cat$ on the full subcategory of complete Segal spaces.

\begin{dfn} \label{dfn:twisted-arrow}
	The \emph{twisted arrow category} of $\sC$ is the category $\Tw(\sC) := (\epsilon^\opp)^\ast(\sC)$.
\end{dfn}

\begin{rmk} \label{rmk:induced-epsilon}
	For any category $\sA$, write $\widehat{\sA} \to \bDelta$ to denote the right fibration which straightens to the complete Segal space which corresponds to $\sA$. Since unstraightening maps precomposition to pullback, we have a pullback square
	\begin{equation*}
		\begin{tikzcd}
			\widehat{\Tw(\sC)} \pbarrow \ar[r, "\epsilon_\sC"] \ar[d] &  \widehat{\sC} \ar[d] \\
			\bDelta \ar[r, "\epsilon"'] & \bDelta
		\end{tikzcd}
	\end{equation*}
	for any $\sC \in \Cat$.
\end{rmk}

After unravelling the definition we see that
\begin{equation*}
	\Tw(\sC)_n \simeq \Map([n], \Tw(\sC)) \simeq \Map([2n+1], \sC) \simeq \sC_{2n+1}
\end{equation*}
naturally in $[n]$. Here are some properties of $\Tw(\sC)$ that fall out from this definition and from the action of $\epsilon$ on morphisms given in \Cref{eqn:epsilon-on-morphisms}:
\begin{enumerate}[label=(\roman*)]
	\item the space of objects of $\Tw(\sC)$ is equivalent to the space of morphisms of $\sC$; we use $\lrfloor{f} \in \Tw(\sC)_0$ when we want to think of $f \in \sC_0$ as an object of $\Tw(\sC)$;
	\item the space of morphisms $\Map_{\Tw(\sC)}(\lrfloor{f}, \lrfloor{g})$, which is given by the pullback square
	\begin{equation*}
		\begin{tikzcd}
			\Map_{\Tw(\sC)}(\lrfloor{f}, \lrfloor{g}) \pbarrow \ar[d] \ar[r] & \Tw(\sC)_1 \simeq \sC_3 \ar[d] \\
			\{(\lrfloor{f}, \lrfloor{g})\} \ar[r] & (\Tw(\sC)_0)^{\times 2} \simeq (\sC_1)^{\times 2}
		\end{tikzcd}
	\end{equation*}
	is equivalent to the space of pairs $(a,b)$ of morphisms in $\sC$ equipped with an equivalence $g \simeq b \circ f \circ a$; we use $[b;f;a] : \lrfloor{f} \to \lrfloor{g}$ to denote the morphism corresponding to such data;
	\item the composition in $\Tw(\sC)$ is inherited from $\sC$: given two morphisms $[b;f;a] : \lrfloor{f} \to \lrfloor{g}$ and $[d;g;c] : \lrfloor{g} \to \lrfloor{h}$, their composite is the morphism
	\begin{equation*}
		[d;g;c] \circ [b;f;a] \simeq [d \circ b;f;a \circ c]; 
	\end{equation*}
	\item a morphism $[b;f;a]$ is invertible in $\Tw(\sC)$ if and only if $a$ and $b$ are invertible in $\sC$; by the completeness of $\sC$, this is the same as saying that $a$ and $b$ are equivalent (in $\sC_1 = \Map([1], \sC)$) to identity morphisms in $\sC$;
	\item the identity morphism of an object $\lrfloor{f}$ is $[\id(\tau(f));f;\id(\sigma(f))]$, where $\sigma$ and $\tau$ respectively denote the source and target operations on morphisms.
\end{enumerate}

\subsection{The twisted arrow category as the unstraightening of the mapping space functor}

Fix a $[k] \in \bDelta$ and consider the two inclusions $[k]^\opp \to \epsilon([k])$ and $[k] \to \epsilon([k])$ coming from the equivalence $\epsilon([k]) \simeq [k]^\opp \usqcup{[0]} [1] \usqcup{[0]} [k]$. These are natural in $[k]$ and so they determine two natural transformations $\mrm{rev} \to \epsilon$ and $\id \to \epsilon$ of endofunctors of $\bDelta$, where $\mrm{rev}$ is the functor which reverses the linear ordering on the elements of $\bDelta$. Precomposition by these functors then yields two natural transformations $\Tw \to (-)^\opp$ and $\Tw \to \id$ of endofunctors on $\Cat$, meaning that for any $\sC \in \Cat$ we get natural functors $\Tw(\sC) \to \sC^\opp$ and $\Tw(\sC) \to \sC$. On objects, these functors are given by $\lrfloor{f} \mapsto \sigma(f)$ and $\lrfloor{f} \mapsto \tau(f)$, respectively.

\begin{fct}[{\cite[Proposition 5.2.1.11]{HA2017} (appropriately dualized)}] \label{fct:twisted-arrow-is-unstraightening}
	The induced functor $\Tw(\sC) \to \sC^\opp \times \sC$ is a left fibration whose straightening is the mapping space functor $\Map_\sC(-,-) : \sC^\opp \times \sC \to \Spc$.
\end{fct}

\begin{rmk}
	The left fibration $\sM_\sC \to \sC^\opp \times \sC$ corresponding to $\Map_\sC(-,-)$ can be computed as the pullback
	\begin{equation*}
		\begin{tikzcd}
			\sM_\sC \pbarrow \ar[r] \ar[d] & \Spc_{\ast/} \ar[d] \\
			\sC^\opp \times \sC \ar[r, "{\Map_{\sC}(-,-)}"'] & \Spc
		\end{tikzcd}
	\end{equation*}
	and one can quickly observe, using this description, that the objects and morphisms of $\sM_\sC$ match with those of $\Tw(\sC)$. Indeed, an object in $\sM_\sC$ is a triple $(x,y,(M_{x,y},f))$ where $M_{x,y}$ is a pointed space equipped with an equivalence to $\Map_\sC(x,y)$ and $f \in \Map_\sC(x,y)$ is the image of the basepoint of $M_{x,y}$ under this equivalence; all of this data can be reduced to the data of $f$ since $\sigma(f) \simeq x$ and $\tau(f) \simeq y$. Similarly, a morphism $(x,y,(M_{x,y},f)) \to (x',y',(M_{x',y'},f'))$ in $\sM$ is given by a pair of morphisms $(a : x' \to x, b : y \to y')$ in $\sC$ and a map $M_{x,y} \to M_{x',y'}$ of pointed spaces which gets identified to the map $b_\ast \circ a^\ast : \Map_\sC(x,y) \to \Map_\sC(x',y')$ under the equivalence above; in particular $f'$ is in the image of $f$ under $b_\ast \circ a^\ast$, i.e. $f' \simeq b \circ f \circ a$.
\end{rmk}

\subsection{The twisted arrow category as a localization}

Consider the right fibration $\pi : \widehat{\sC} \to \bDelta$ which straightens to the complete Segal space corresponding to $\sC$. The objects of $\widehat{\sC}$ are pairs $([n],x)$ with $x \in \sC_n$, and the morphisms $\widetilde{[\vphi]} : ([m],x) \to ([n],y)$ sitting over $[\vphi] : [m] \to [n]$ are given by equivalences $x \simeq [\vphi]^\ast(y)$ in $\sC_m$.

\begin{dfn}
	Let $A \sub \Mor(\bDelta)$ denote the space of active morphisms and write $\bDelta_{\mrm{act}}$ for the subcategory of $\bDelta$ spanned by the active morphisms. Let $A_{\widehat{\sC}} \sub \Mor(\widehat{\sC})$ denote the subspace of morphisms in $\widehat{\sC}$ which project down to an active morphism in $\bDelta$ under $\pi$. The \emph{flattening} of $\sC$ is the category $\flat(\sC) := \widehat{\sC}[A_{\widehat{\sC}}^{-1}]$ obtained by localizing $\widehat{\sC}$ at $A_{\widehat{\sC}}$.
\end{dfn}

\begin{thm} \label[thm]{thm:twisted-arrow-is-flattening}
	There is an equivalence $\Tw(\sC) \simeq \flat(\sC)$, natural in $\sC$.
\end{thm}

The theorem follows directly from a slightly more general result about right fibrations over $\bDelta$, which we are now going to set up and prove. We will need the following fact about localizations of relative categories:

\begin{fct}[{\cite[Theorem 1.1]{AC2026}}] \label{fct:relative-nerve}
	If $(\sB, W)$ is a relative category (a category $\sB$ equipped with a subspace $W \sub \Mor(\sB)$ closed under equivalences and composition) and $\sW$ denotes the wide subcategory of $\sB$ spanned by the morphisms of $W$, recall that the relative nerve of $(\sB, W)$ is the simplicial space
	\begin{equation*}
		N(\sB, W) : \bDelta^\opp \to \Spc, \qquad [n] \mapsto \lrnorm{\Fun([n], \sB) \utimes{\sB^{\times (n+1)}} \sW^{\times (n+1)}}.
	\end{equation*}
	Then there is an equivalence $\sB[W^{-1}] \simeq \mrm{ac}(N(\sB, W))$ of categories, natural in $(\sB, W)$, where $\mrm{ac} : \Fun(\bDelta^\opp,\Spc) \to \Cat$ denotes the left adjoint of the subcategory inclusion $\Cat \sub \Fun(\bDelta^\opp,\Spc)$.
\end{fct}

In the next proposition we let $L \sub \Mor(\bDelta)$ denote the space of last-vertex morphisms, namely those maps of linearly ordered sets which preserve the maximum element, and write $\bDelta_{\mrm{lv}}$ for the subcategory of $\bDelta$ spanned by the morphisms in $L$.

\begin{prp} \label{prp:localization-at-lv-vs-act}
	Let $\pi : \sE \to \bDelta$ be a right fibration and consider the category $\epsilon^\ast \sE$ defined by the pullback square
	\begin{equation*}
		\begin{tikzcd}
			\epsilon^\ast \sE \pbarrow \ar[d, "\epsilon^\ast \pi"'] \ar[r, "\epsilon_\sE"] & \sE \ar[d, "\pi"] \\
			\bDelta \ar[r, "\epsilon"'] & \bDelta
		\end{tikzcd}
	\end{equation*}
	Write
	\begin{equation*}
		\sL_{\epsilon^\ast \sE} := \bDelta_{\mrm{lv}} \utimes{\bDelta} \epsilon^\ast \sE, \qquad \sA_{\sE} := \bDelta_{\mrm{act}} \utimes{\bDelta} \sE,
	\end{equation*}
	and let $L_{\epsilon^\ast \sE} := \Mor(\sL_{\epsilon^\ast \sE})$ and $A_{\sE} := \Mor(\sA_{\sE})$. Then the functor $\epsilon_\sE$ induces an equivalence of categories
	\begin{equation*}
		(\epsilon^\ast \sE)[L_{\epsilon^\ast \sE}^{-1}] \simeq \sE[A_{\sE}^{-1}]
	\end{equation*}
	that is natural in $(\pi : \sE \to \bDelta) \in \mss{RFib}(\bDelta)$.
\end{prp}

\begin{proof}
	We will show that the functor $\epsilon_\sE : \epsilon^\ast \sE \to \sE$ induces an equivalence $N(\epsilon^\ast \sE, L_{\epsilon^\ast \sE}) \simeq N(\sE, A_{\sE})$ of simplicial spaces, and the result will follow from \Cref{fct:relative-nerve}. Observe that the functor $\epsilon : \bDelta \to \bDelta$ sends $L$ to $A$, as can be quickly seen from the formula in \Cref{eqn:epsilon-on-morphisms}, and so $\epsilon_\sE$ sends $L_{\epsilon^\ast \sE}$ to $A_{\sE}$. We thus get an induced functor $e : N(\epsilon^\ast \sE, L_{\epsilon^\ast \sE}) \to N(\sE, A_{\sE})$ that is natural in the right fibration $\pi : \sE \to \bDelta$, and all we have to do is to prove that each component $e_n$ is an equivalence.	
	
	We will start by simplifying the space $N(\epsilon^\ast \sE, L_{\epsilon^\ast \sE})_n$. We have a right fibration
	\begin{equation*}
		\rho_n : \Fun([n], \epsilon^\ast \sE) \utimes{(\epsilon^\ast \sE)^{\times (n+1)}} \sL_{\epsilon^\ast \sE}^{\times (n+1)} \to \Fun([n], \bDelta) \utimes{\bDelta^{\times (n+1)}} \bDelta_{\mrm{lv}}^{\times (n+1)} =: \bP_n
	\end{equation*}
	and thus there is an equivalence
	\begin{equation*}
		N(\epsilon^\ast \sE, L_{\epsilon^\ast \sE})_n \simeq \lrnorm{\Fun([n], \epsilon^\ast \sE) \utimes{(\epsilon^\ast \sE)^{\times (n+1)}} \sL_{\epsilon^\ast \sE}^{\times (n+1)}} \simeq \colim_{\bP_n^\opp} R_n
	\end{equation*}
	where $R_n : \bP_n^\opp \to \Spc$ is the straightening of $\rho_n$ (see \cite[Corollary 7.4.5.2]{kerodon}). Observe now that $\bP_n$ has an initial object $I_n$, namely the chain of morphisms
	\begin{equation*}
		I_n : \, \, \left( \, [0] \xlra{[\iota_1]} [1] \xlra{[\iota_2]} [2] \xlra{[\iota_3]} \dotsb \xlra{[\iota_{n-1}]} [n-1] \xlra{[\iota_n]} [n] \, \right)
	\end{equation*}
	where $[\iota_i] : [i-1] \to [i]$ is defined by $\iota_i(j) = j$ for all $j \in [i-1]$. Indeed, let
	\begin{equation*}
		D : \, \, \left( \, [r_0] \xlra{[\vphi_1]} [r_1] \xlra{[\vphi_2]} [r_2] \xlra{[\vphi_3]} \dotsb \xlra{[\vphi_{n-1}]} [r_{n-1}] \xlra{[\vphi_n]} [r_n] \, \right)
	\end{equation*}
	be any other object of $\bP_n$. Then we can inductively define the unique morphism $I_n \to D$, described by a diagram
	\begin{equation*}
		\begin{tikzcd}
			{[0]} \ar[r, "{[\iota_1]}"] \ar[d, "{[\nu_0]}"'] & {[1]} \ar[r, "{[\iota_2]}"] \ar[d, "{[\nu_1]}"'] & {[2]} \ar[r, "{[\iota_3]}"] \ar[d, "{[\nu_2]}"'] & \dotsb \ar[r, "{[\iota_{n-1}]}"] \ar[d] & {[n-1]} \ar[r, "{[\iota_n]}"] \ar[d, "{[\nu_{n-1}]}"'] & {[n]} \ar[d, "{[\nu_n]}"] \\
			{[r_0]} \ar[r, "{[\vphi_1]}"'] & {[r_1]} \ar[r, "{[\vphi_2]}"'] & {[r_2]} \ar[r, "{[\vphi_2]}"'] & \dotsb \ar[r, "{[\vphi_{n-1}]}"'] & {[r_{n-1}]} \ar[r, "{[\vphi_n]}"'] & {[r_n]}
		\end{tikzcd}
	\end{equation*}
	with each $[\nu_i] \in L$, as follows:
	\begin{itemize}
		\item there is a unique choice for a last-vertex map $[\nu_0] : [0] \to [r_0]$, namely $0 \mapsto r_0$;
		\item if we have chosen $[\nu_i] : [i] \to [r_{i}]$, then $[\nu_{i+1}] : [i+1] \to [r_{i+1}]$ is the unique morphism which satisfies $\nu_{i+1}(j) = \nu_{i+1}(\iota_{i+1}(j)) = \vphi_{i+1}(\nu_i(j))$ for any $j \in \{0, \dotsc, i\}$ and $\nu_{i+1}(i+1) = r_{i+1}$.
	\end{itemize}
	Finally, since $I_n \in \bP_n$ is initial, we have an equivalence
	\begin{equation*}
		N(\epsilon^\ast \sE, L_{\epsilon^\ast \sE})_n \simeq \colim_{\bP_n^\opp} R_n \simeq R_n(I_n)
	\end{equation*}
	which, by straightening-unstraightening, amounts to saying that the canonical composite map
	\begin{equation*}
		\rho_n^{-1}(I_n) \to \Fun([n], \epsilon^\ast \sE) \utimes{(\epsilon^\ast \sE)^{\times (n+1)}} \sL_{\epsilon^\ast \sE}^{\times (n+1)} \to N(\epsilon^\ast \sE, L_{\epsilon^\ast \sE})_n
	\end{equation*}
	from the fiber of $\rho_n$ over $I_n$ (nota bene: this is a space, not merely a category!) is an equivalence.
	
	We can run a completely analogous argument to simplify $N(\sE, A_{\sE})_n$: there is a right fibration
	\begin{equation*}
		\psi_n : \Fun([n], \sE) \utimes{(\sE)^{\times (n+1)}} \sA_{\sE}^{\times (n+1)} \to \Fun([n], \bDelta) \utimes{\bDelta^{\times (n+1)}} \bDelta_{\mrm{act}}^{\times (n+1)} =: \bQ_n,
	\end{equation*} 
	the category $\bQ_n$ has an initial object given by the chain of morphisms
	\begin{equation*}
		J_n : \, \, \left( \, \epsilon([0]) \xlra{\epsilon([\iota_1])} \epsilon([1]) \xlra{\epsilon([\iota_2])} \epsilon([2]) \xlra{\epsilon([\iota_3])} \dotsb \xlra{\epsilon([\iota_{n-1}])} \epsilon([n-1]) \xlra{\epsilon([\iota_n])} \epsilon([n]) \, \right),
	\end{equation*}
	and the canonical composite map
	\begin{equation*}
		\psi_n^{-1}(J_n) \to \Fun([n], \sE) \utimes{(\sE)^{\times (n+1)}} \sA_{\sE}^{\times (n+1)} \to N(\sE, A_{\sE})_n
	\end{equation*}
	from the fiber of $\psi_n$ over $J_n$ is an equivalence.
	
	We conclude that we have a commutative square
	\begin{equation*}
		\begin{tikzcd}
			\rho_n^{-1}(I_n) \ar[r, "e'_n"] \ar[d, "\simeq"'] & \psi_n^{-1}(J_n) \ar[d, "\simeq"] \\
			N(\epsilon^\ast \sE, L_{\epsilon^\ast \sE})_n \ar[r, "e_n"'] & N(\sE, A_{\sE})_n
		\end{tikzcd}
	\end{equation*}
	where $e'_n$ is simply the restriction on fibers of the functor
	\begin{equation*}
		\Fun([n], \epsilon^\ast \sE) \utimes{(\epsilon^\ast \sE)^{\times (n+1)}} \sL_{\epsilon^\ast \sE}^{\times (n+1)} \to \Fun([n], \sE) \utimes{(\sE)^{\times (n+1)}} \sA_{\sE}^{\times (n+1)}
	\end{equation*}
	induced by $\epsilon_\sE$. The top map $e'_n$ fits into another commutative square
	\begin{equation*}
		\begin{tikzcd}
			\rho_n^{-1}(I_n) \ar[r, "e'_n"] \ar[d] & \psi_n^{-1}(J_n) \ar[d] \\
			(\epsilon^\star \sE)_n \ar[r, "(\epsilon_\sE)_n"', "\simeq"] & \sE_{\epsilon([n])}
		\end{tikzcd}
	\end{equation*}
	where the vertical maps are obtained by forgetting a chain of $n$ morphisms to its last vertex. But these vertical maps are equivalences, since the points of both $\rho_n^{-1}(I_n)$ and $\psi_n^{-1}(J_n)$ can be fully recovered from their last vertices by taking repeated cartesian lifts of the morphisms $[\iota_i]$ and $\epsilon([\iota_i])$. Therefore $e_n'$ is an equivalence, which finally implies that $e_n$ is an equivalence, thus concluding the proof.
\end{proof}

\begin{proof}[Proof of \Cref{thm:twisted-arrow-is-flattening}]
	By \Cref{rmk:induced-epsilon} we have that $\widehat{\Tw(\sC)} \simeq \epsilon^\ast \widehat{\sC}$ (as right fibrations over $\bDelta$) and by \cite[Proposition 2.12]{Haugseng2022} we have $\Tw(\sC) \simeq \widehat{\Tw(\sC)}[L_{\Tw(\sC)}^{-1}]$, and these two equivalences are natural in $\sC$. Therefore \Cref{prp:localization-at-lv-vs-act} gives us an equivalence
	\begin{equation*}
		\Tw(\sC) \simeq \widehat{\Tw(\sC)}[L_{\Tw(\sC)}^{-1}] \simeq (\epsilon^\ast \widehat{\sC})[L_{\epsilon^\ast \widehat{\sC}}^{-1}] \simeq \widehat{\sC}[A_{\widehat{\sC}}^{-1}] = \flat(\sC)
	\end{equation*}
	naturally in $(\pi : \widehat{\sC} \to \bDelta) \in \mss{RFib}(\bDelta)$, and hence naturally in $\sC \in \Cat$.
\end{proof}

\begin{rmk}
	It's quite possible that \Cref{thm:twisted-arrow-is-flattening} can be proved directly from the arguments of \cite[Section 3]{Haugseng2022}, in particular using Proposition 3.5 and the fact that the class of active morphisms in $\bDelta$ is precisely the intersection of the classes of initial-vertex and last-vertex morphisms. Feel free to reach out if you know how to do this!
\end{rmk}

\subsection{The twisted arrow category as a colimit of free cospans}

\begin{dfn}[{Dual of \cite[Definition 5.1, Remark 5.4]{Haugseng2018}}] \label{dfn:cospan}
	The \emph{free cospan of height $n$} is the category $\bSigma^n := (\bDelta_{\mrm{int}})_{/[n]}$. This construction defines a functor $\bSigma^\bullet : \bDelta \to \Cat$.
\end{dfn}

\begin{rmk}
	The category $\bSigma^n$ is, in fact, a poset, namely the poset of subintervals of $[n]$ ordered by inclusion. We can depict it graphically as a pyramid with $n+1$ layers, each layer corresponding to the length of the subinterval. For example, here is $\bSigma^4$:
	\begin{equation*}
		\begin{tikzcd}[sstyle]
			\blue{\bullet} \ar[dr] & & \blue{\bullet} \ar[dr] \ar[dl] & & \blue{\bullet} \ar[dr] \ar[dl] & & \blue{\bullet} \ar[dr] \ar[dl] & & \blue{\bullet} \ar[dl] \\
			& \red{\bullet} \ar[dr] & & \red{\bullet} \ar[dr] \ar[dl] & & \red{\bullet} \ar[dr] \ar[dl] & & \red{\bullet} \ar[dl] & \\
			& & \pink{\bullet} \ar[dr] & & \pink{\bullet} \ar[dr] \ar[dl] & & \pink{\bullet} \ar[dl] & & \\
			& & & \yellow{\bullet} \ar[dr] & & \yellow{\bullet} \ar[dl] & & & \\
			& & & & \green{\bullet} & & & &
		\end{tikzcd}
	\end{equation*}
	The blue dots correspond to the intervals of length $0$, the red dots those of length $1$, and so on until the green dot, which corresponds to the only interval of length $4$.
\end{rmk}

\begin{rmk}
	It can be easily shown that there is an equivalence $\bSigma^n \simeq \Tw([n])$, natural in $[n] \in \bDelta$, and so the functor $\bSigma^\bullet : \bDelta \to \Cat$ is precisely the restriction of $\Tw : \Cat \to \Cat$ to the full subcategory $\bDelta \sub \Cat$.
\end{rmk}

We can form a cocartesian fibration $\tau : \widehat{\bSigma} \to \bDelta$ by straightening $\bSigma^\bullet$. The objects of $\widehat{\bSigma}$ are given by pairs $([n], S)$, where $S \sub [n]$ is a subinterval, and a quick check will show that the $\tau$-cartesian morphisms $([m], R) \to ([n], S)$ are given by maps $[\vphi] : [m] \to [n]$ in $\bDelta$ such that the interval closure of $\vphi(R)$ in $[n]$ is equal to $S$. Consider the pullback square
\begin{equation} \label{eqn:pullback-square-defining-tau-C}
	\begin{tikzcd}
		\widehat{\sC}_+ \pbarrow \ar[r, "\tau_\sC"] \ar[d, "\tau^\ast \pi"'] & \widehat{\sC} \ar[d, "\pi"] \\
		\widehat{\bSigma} \ar[r, "\tau"'] & \bDelta
	\end{tikzcd}
\end{equation}
and denote by $C \sub \Mor(\widehat{\sC}_+)$ the collection of $\tau_\sC$-cocartesian morphisms in $\widehat{\sC}_+$, namely those which map to $\tau$-cocartesian morphisms in $\widehat{\bSigma}$ under the projection.

\begin{prp} \label{prp:flattening-is-enhanced-localization}
	There is an equivalence $\flat(\sC) \simeq \widehat{\sC}_+[C^{-1}]$ of categories, natural in $\sC$.
\end{prp}

\begin{proof}
	Our proof is a straightforward adaptation and simplification of the proof of \cite[Corollary 2.11]{Haugseng2022}. 
	
	We first construct two functors $\kappa : \bDelta \to \widehat{\bSigma}$ and $\lambda : \widehat{\bSigma} \to \bDelta$ and an adjunction $\kappa \dashv \lambda$. Set
	\begin{equation*}
		\kappa : [n] \mapsto ([n], [n]) \qquad \text{and} \qquad \lambda : ([n], S) \mapsto [\ell(S)]
	\end{equation*}
	where $\ell(S)$ is the length of the interval $S$. Both assignments are manifestly functorial. Moreover, we have
	\begin{align*}
		\Map_{\widehat{\bSigma}}(\kappa([m]), ([n], S)) & = \Map_{\widehat{\bSigma}}(([m], [m]), ([n], S)) \\
		& \simeq \{ [\vphi] : [m] \to [n] \mid \vphi([m]) \sub S \sub [n] \} \\
		& \simeq \Map_{\bDelta}([m], [\ell(S)]) \\
		& = \Map_{\bDelta}([m], \lambda([n], S)),
	\end{align*}
	which gives the adjunction. 
	
	Now we will show that it lifts to an adjunction $\kappa_\sC \dashv \lambda_\sC$ of functors $\widehat{\sC} \rightleftarrows \widehat{\sC}_+$. The functor $\kappa_\sC : \widehat{\sC} \to \widehat{\sC}_+$ is defined as in the pullback diagram
	\begin{equation*}
		\begin{tikzcd}
			\widehat{\sC} \ar[r, "\kappa_\sC"] \pbarrow \ar[d, "\pi"'] & \widehat{\sC}_+ \pbarrow \ar[r, "\tau_\sC"] \ar[d, "\tau^\ast \pi"'] & \widehat{\sC} \ar[d, "\pi"] \\
			\bDelta \ar[r, "\kappa"'] & \widehat{\bSigma} \ar[r, "\tau"'] & \bDelta
		\end{tikzcd}
	\end{equation*}
	where the top left corner can be identified with $\widehat{\sC}$ since $\tau \circ \kappa \simeq \id$ and the outer rectangle is a pullback. By \cite[Lemma 4.14]{Haugseng2018}, since the middle vertical map is a cartesian fibration and $\kappa$ has a right adjoint $\lambda$, we see that $\kappa_\sC$ also has a right adjoint $\lambda_\sC$.
	
	Finally, consider the following four claims:
	\begin{enumerate}[label=(\roman*)]
		\item $\kappa_\sC$ takes active morphisms in $\widehat{\sC}$ to $\tau_\sC$-cocartesian morphisms in $\widehat{\sC}_+$;
		\item $\lambda_\sC$ takes $\tau_\sC$-cocartesian morphisms in $\widehat{\sC}_+$ to active morphisms in $\widehat{\sC}$;
		\item the unit map $([n], x) \to (\lambda_\sC \circ \kappa_\sC)([n], x)$ is active;
		\item the counit map $(\kappa_\sC \circ \lambda_\sC) ([n], x, S) \to ([n], x, S)$ is $\tau_\sC$-cocartesian.
	\end{enumerate}
	Recall that $\tau_\sC$-cocartesian morphisms are those that map to $\tau$-cocartesian morphisms, which in turn are those morphisms $([m], R) \to ([n], S)$ given by maps $[\vphi] : [m] \to [n]$ in $\bDelta$ such that the interval closure of $\vphi(R)$ in $[n]$ is equal to $S$. Therefore (i) and (ii) follow immediately since the analogous statements are true for $\tau$, $\kappa$, and $\lambda$. The unit map is an equivalence since $\lambda \circ \kappa \simeq \id$, and so (iii) holds since all equivalences are active. Finally, the counit map can be identified with the map
	\begin{equation*}
		([\ell(S)], x_S, [\ell(S)]) \to ([n], x, S)
	\end{equation*}
	in $\widehat{\sC}_+$ (where $x_S$ is the image of $x$ under the map $\sC_n \to \sC_{[\ell(S)]}$ induced by the inclusion $[\ell(S)] \simeq S \hookrightarrow [n]$) which sits over the $\tau$-cocartesian morphism
	\begin{equation*}
		([\ell(S)], [\ell(S)]) \to ([n], S)
	\end{equation*}
	in $\widehat{\bSigma}$, and so (iv) holds.
	
	Using claims (i) and (ii) we get an induced adjunction
	\begin{equation*}
		\kappa_\sC : \widehat{\sC}[A_\sC^{-1}] \rightleftarrows \widehat{\sC}_+[C^{-1}] : \lambda_\sC
	\end{equation*}
	between the localization of the two relative categories, and claims (iii) and (iv) tell us that the unit and counit maps in this adjunction are invertible, which tells us that the adjunction is in fact an equivalence. As the construction of the adjoint functors was natural in $\sC$, so is this equivalence.
\end{proof}

\begin{thm} \label{thm:twisted-arrow-is-colimit-of-cospans}
	There is an equivalence
	\begin{equation*}
		\Tw(\sC) \simeq \colim_{([n], x) \in \widehat{\sC}} \bSigma^n
	\end{equation*}
	of categories, natural in $\sC$.
\end{thm}

\begin{proof}
	By \Cref{thm:twisted-arrow-is-flattening} and \Cref{prp:flattening-is-enhanced-localization} we have an equivalence $\Tw(\sC) \simeq \flat(\sC) \simeq \widehat{\sC}_+[C^{-1}]$, and by \cite[Corollary 7.4.5.2]{kerodon} we have an equivalence between $\widehat{\sC}_+[C^{-1}]$ and the colimit of the functor classified by $\tau_\sC : \widehat{\sC}_+ \to \widehat{\sC}$. But $\tau_\sC$ is the pullback of $\tau$ along $\pi$, so the functor classified by it is equivalent to $\bSigma^\bullet \circ \pi : \widehat{\sC} \to \Cat$. This is exactly the functor $([n], x) \mapsto \bSigma^n$ in the statement, and so we're done.
\end{proof}

\begin{rmk}
	The canonical functor $\widehat{x} : \bSigma^n \to \displaystyle \colim_{([n], x) \in \widehat{\sC}} \bSigma^n \simeq \Tw(\sC)$ corresponding to $x \in \sC_n$ sends an object $[\iota] \in \bSigma^n$ (i.e. an inert morphism into $[n]$) to the object $\lrfloor{[\omega]^\ast ([\iota]^\ast(x))} \in \Tw(\sC)$, where $[\omega]$ is the unique active morphism from $[1]$. It is clearer to see what $\widehat{x}$ does if we first lift it to $\widehat{\sC}$. In that situation, if $x$ corresponds to the chain of composable morphisms $(x_1, x_2, \dotsc, x_n)$ and $[\iota] : [k] \to [n]$ is inert then
	\begin{equation*}
		\widehat{x}([\iota]) \simeq ([k], (x_{\iota(0,1)}, x_{\iota(1,2)}, \dotsc, x_{\iota(k-1,k)}) \in \widehat{\sC},
	\end{equation*}
	where $x_{\iota(i-1, i)}$ is the pullback of $x$ under the composite map $\{i-1, i\} \to [k] \xlra{[\iota]} [n]$.
\end{rmk}

\section{Cospans and twisted arrows} \label{sec:cospans}

\subsection{Trading composition for pushouts} \label{sec:pushouts}

Consider a morphism $f : x \to y$ in $\sC$. This induces a cospan 
\begin{equation*}
	\begin{tikzcd}
		\lrfloor{\id(x)} \ar[dr, "{[f; \, \id(x); \, \id(x)]}"'] & & \lrfloor{\id(y)} \ar[dl, "{[\id(y); \, \id(y) ; \,f]}"] \\
		& \lrfloor{f} &
	\end{tikzcd}
\end{equation*}
in $\Tw(\sC)$; recall that the two morphisms correspond to the two factorizations
\begin{equation*}
	f \simeq f \circ \id(x) \circ \id(x) \qquad \text{and} \qquad f \simeq \id(y) \circ \id(y) \circ f
\end{equation*}
of $f$ (see \Cref{sec:first-recipe}).

If we have two composable morphisms $f : x \to y$ and $g : y \to z$ in $\sC$ then we instead obtain a cospan of height $2$, namely
\begin{equation*}
	\begin{tikzcd}
		\lrfloor{\id(x)} \ar[dr, "{[f; \, \id(x); \, \id(x)]}"'] & & \lrfloor{\id(y)} \ar[dl, "{[\id(y); \, \id(y) ; \,f]}" description] \ar[dr, "{[g; \, \id(y); \, \id(y)]}" description] & & \lrfloor{\id(z)} \ar[dl, "{[\id(z); \, \id(z) ; \,g]}"] \\
		& \lrfloor{f} \ar[dr, "{[g; \, f ; \, \id(x)]}"'] & & \lrfloor{g} \ar[dl, "{[\id(z); \, g ; \,f]}"] & \\
		& & \lrfloor{g \circ f} & & 
	\end{tikzcd}
\end{equation*}
It is easy to check that the square in the middle is indeed commutative: both ways of composing the sides yield the morphism $[g; \id(y); f] : \lrfloor{\id(y)} \to \lrfloor{g \circ f}$.

\begin{prp} \label{prp:pushout-is-composition}
	Let $f : x \to y$ and $g : y \to z$ be two composable morphisms in $\sC$. Then the commutative square
	\begin{equation*}
		\begin{tikzcd}
			\lrfloor{\id(y)} \ar[d, "{[\id(y); \, \id(y) ; \,f]}"'] \ar[rr, "{[g; \, \id(y); \, \id(y)]}"] & & \lrfloor{g} \ar[d, "{[\id(z); \, g ; \,f]}"] \\
			\lrfloor{f} \ar[rr, "{[g; \, f ; \, \id(x)]}"'] & & \lrfloor{g \circ f}
		\end{tikzcd}
	\end{equation*}
	is a pushout square in $\Tw(\sC)$.
\end{prp}

\begin{proof}
	We present a ``pointwise'' argument that can easily be turned to a purely formal argument using the formulas for the spaces of morphisms in $\Tw(\sC)$ and various manipulations of pullback squares.
	
	Let $\lrfloor{h}$ be any object of $\Tw(\sC)$. The space of commutative squares
	\begin{equation*}
		\begin{tikzcd}
			\lrfloor{\id(y)} \ar[d, "{[\id(y); \, \id(y) ; \,f]}"'] \ar[rr, "{[g; \, \id(y); \, \id(y)]}"] & & \lrfloor{g} \ar[d, "{[d; \, g ; \, c]}"] \\
			\lrfloor{f} \ar[rr, "{[b; \, f ; \, a]}"'] & & \lrfloor{h}
		\end{tikzcd}
	\end{equation*}
	is equivalent to the space of quadruples of morphisms $(a,b,c,d)$ in $\sC$ equipped with equivalences $b \simeq d \circ g$, $c \simeq f \circ a$, and $b \circ f \circ a \simeq h \simeq d \circ g \circ c$. This is in turn equivalent to the space of pairs of morphisms $(a, d)$ in $\sC$ equipped with an equivalence
	\begin{equation*}
		h \simeq d \circ (g \circ f) \circ a.
	\end{equation*} 
	Therefore this space is equivalent the space of morphisms $[d; g \circ f; a] : \lrfloor{g \circ f} \to \lrfloor{h}$, which proves that $\lrfloor{g \circ f} \simeq \lrfloor{f} \usqcup{\lrfloor{\id(y)}} \lrfloor{g}$.
\end{proof}

\begin{rmk}
	\Cref{prp:pushout-is-composition} says that the composition of morphisms in $\sC$ can be equivalently performed as the pushout of a certain span in $\Tw(\sC)$. Note, however, that arbitrary spans in $\Tw(\sC)$ might not admit a pushout.
\end{rmk}

A similar argument can be used to prove a slightly stronger statement:

\begin{prp} \label{prp:pushout-is-composition-again}
	For every three composable morphisms $f : w \to x$, $g : x \to y$, and $h : y \to z$ in $\sC$, the commutative square
	\begin{equation*}
		\begin{tikzcd}
			\lrfloor{g} \ar[d, "{[\id(y); \, g ; \,f]}"'] \ar[rr, "{[h; \, g; \, \id(x)]}"] & & \lrfloor{h \circ g} \ar[d, "{[\id(z); \, h \circ g ; \,f]}"] \\
			\lrfloor{g \circ f} \ar[rr, "{[h; \, g \circ f ; \, \id(w)]}"'] & & \lrfloor{h \circ g \circ f}
		\end{tikzcd}
	\end{equation*}
	in $\Tw(\sC)$ is a pushout square.
\end{prp}

\subsection{Recovering a category from its twisted arrows}

The punchline of \Cref{prp:pushout-is-composition-again} is that $\Tw(\sC)$ can be equipped with the structure of (the dual of) an adequate triple, originally due to \cite{Barwick2017}.

\begin{dfn} \label{dfn:coadjoint-triple}
	A \emph{coadequate triple} $(\sA, L_\sA, R_\sA)$ (often abbreviated by just $\sA$ if the context is clear) consists of a category $\sA$ and two subspaces $L_\sA, R_\sA \sub \Mor(\sA)$ containing all equivalences and satisfying the following property: for any pair of morphisms $(l : w \to x) \in L_\sA$ and $(r : w \to y) \in R_\sA$ there is a pushout square
	\begin{equation*}
		\begin{tikzcd}
			w \poarrow \ar[r, "l"] \ar[d, "r"'] & x \ar[d, "r'"] \\
			y \ar[r, "l'"'] & z
		\end{tikzcd}
	\end{equation*}
	such that $l' \in L_\sA$ and $r' \in R_\sA$; we call such pushout squares \emph{distinguished}, and we use the same term for the cospans of the form $w \xlla{l} x \xlra{r} y$. We use $\CAT$ to denote the category of coadequate triples, whose morphisms $(\sA, L_\sA, R_\sA) \to (\sB, L_\sB, R_\sB)$ are functors $F : \sA \to \sB$ such that $F$ preserves the distinguished pushout squares.
\end{dfn}

\begin{rmk}
	Since $L$ and $R$ contain all equivalences, if $F$ preserves distinguished pushout squares then it also satisfies $F(L_\sA) \sub L_\sB$ and $F(R_\sA) \sub R_\sB$.
\end{rmk}

In our case, we can define $L_{\Tw(\sC)}, R_{\Tw(\sC)} \sub \Mor(\Tw(\sC)) \simeq \{ [b;f;a] \mid (a,f,b) \in \sC_3\}$ to be the subspaces of morphisms of $\Tw(\sC)$ of the form $[b;f;\id(x)]$ and $[\id(y);f;a]$, respectively. Then \Cref{prp:pushout-is-composition-again} guarantees that the functor $\Tw : \Cat \to \Cat$ lifts to a functor $\Tw : \Cat \to \CAT$.

\begin{fct}[{Dual of \cite[Theorem 2.13]{HHLN2023}}]
	There exists a functor $\Cospan : \CAT \to \Cat$ such that
	\begin{equation*}
		\Map([n], \Cospan(\sA)) \simeq \Map_{\CAT}(\Tw([n]), \sA) \simeq \Map_{\CAT}(\bSigma^n, \sA),
	\end{equation*}
	naturally in $[n] \in \bDelta$.
\end{fct}

\begin{rmk}
	The formula tells us that the objects of $\Cospan(\sA)$ are the same as the objects of $\sA$, while the morphisms are given by the space $L_\sA \utimes{\sA^\simeq} R_\sA$ of cospans whose forward leg is in $L_\sA$ and whose backward leg is in $R_\sA$. Composition is given by taking distinguished pushouts.
\end{rmk}

\begin{thm}[{\cite[Theorem A]{HHLN2023}}] \label{thm:adjunction}
	There is an adjunction $\Tw : \Cat \rightleftarrows \CAT : \Cospan$. 
\end{thm}

\begin{proof}
	Fix $\sC \in \Cat$ and $\sA \in \CAT$. By \Cref{thm:twisted-arrow-is-colimit-of-cospans} we have an equivalence
	\begin{equation*}
		\Map_\Cat(\Tw(\sC), \sA) \simeq \lim_{([n], x) \in \widehat{\sC}} \Map_\Cat(\bSigma^n, \sA)
	\end{equation*}
	which extends to a diagram
	\begin{equation*}
		\begin{tikzcd}
			\Map_\CAT(\Tw(\sC), \sA) \ar[d, hook] \ar[r] & \displaystyle \lim_{([n], x) \in \widehat{\sC}} \Map_\CAT(\bSigma^n, \sA) \ar[d, hook] \\
			\Map_\Cat(\Tw(\sC), \sA) \ar[r, "\simeq"'] & \displaystyle \lim_{([n], x) \in \widehat{\sC}} \Map_\Cat(\bSigma^n, \sA)
		\end{tikzcd}
	\end{equation*}
	of subspaces; the bottom map restricts to the top map since the canonical functors $\widehat{x} : \bSigma^n \to \Tw(\sC)$ are precisely $\Tw(x : [n] \to \sC)$, and so for any $F \in \Map_\CAT(\Tw(\sC), \sA)$ and any $x \in \sC_n$ the composition $\bSigma^n \xlra{\widehat{x}} \Tw(\sC) \xlra{F} \sA$ is again a morphism of coadmissible triples. 
	
	To show that the top map is also an equivalence it will be enough to show that any point $(F_{[n],x})_{[n],x}$ of $\displaystyle \lim_{([n], x) \in \widehat{\sC}} \Map_\CAT(\bSigma^n, \sA)$ comes from a functor of coadmissible triples $F \in \Map_\CAT(\Tw(\sC), \sA)$. The bottom equivalence tells us that there exists some functor $F : \Tw(\sC) \to \sA$ of categories lifting $(F_{[n],x})_{[n],x}$. Now let 
	\begin{equation} \label{eqn:distinguished-square}
		\begin{tikzcd}
			\lrfloor{g} \pooarrow \ar[d, "{[\id(y); \, g ; \,f]}"'] \ar[rr, "{[h; \, g; \, \id(x)]}"] & & \lrfloor{h \circ g} \ar[d, "{[\id(z); \, h \circ g ; \,f]}"] \\
			\lrfloor{g \circ f} \ar[rr, "{[h; \, g \circ f ; \, \id(w)]}"'] & & \lrfloor{h \circ g \circ f}
		\end{tikzcd}
	\end{equation}
	be a distinguished pushout square corresponding to the triple of composable morphisms $x = (f, g, h) \in \sC_1 \utimes{\sC_0} \sC_1 \utimes{\sC_0} \sC_1 \simeq \sC_3$ and consider the cospan of height $3$ in $\Tw(\sC)$ given by
	\begin{equation*}
		\begin{tikzcd}
			& & & \lrfloor{z} \ar[d] \\
			& & \lrfloor{y} \poarrow \ar[r] \ar[d] & \lrfloor{h} \ar[d] \\
			& \lrfloor{x} \poarrow \ar[r] \ar[d] & \lrfloor{g} \poarrow \ar[d] \ar[r] & \lrfloor{h \circ g} \ar[d] \\
			\lrfloor{w} \ar[r] & \lrfloor{f} \ar[r] & \lrfloor{g \circ f} \ar[r] & \lrfloor{h \circ g \circ f}
		\end{tikzcd}
	\end{equation*}
	Then this cospan corresponds to the functor $\widehat{x} : \bSigma^3 \to \Tw(\sC)$ whose composite with $F$ is precisely $F_{[3],x}$, a morphism of coadequate triples, which implies that $F$ preserves the distinguished square in \Cref{eqn:distinguished-square}. Therefore $F$ is a morphism of coadmissible triples, i.e. $F \in \Map_\CAT(\Tw(\sC), \sA)$, as desired.
	
	Finally, we have a chain of equivalences
	\begin{align*}
		\Map_\CAT(\Tw(\sC), \sA) & \simeq \lim_{([n], x) \in \widehat{\sC}} \Map_\CAT(\bSigma^n, \sA) \\
		& \simeq \lim_{([n], x) \in \widehat{\sC}} \Map([n], \Cospan(\sA)) \\
		& \simeq \Map \left( \colim_{([n], x) \in \widehat{\sC}} [n], \Cospan(\sA) \right) \\
		& \simeq \Map(\sC, \Cospan(\sA)),
	\end{align*}
	which proves the adjunction $\Tw \dashv \Cospan$.
\end{proof}

\begin{crl}
	The equivalence $\Tw(\sC) \simeq \colim_{([n], x)} \bSigma^n$ holds true when the colimit is taken in $\CAT$.
\end{crl}

\begin{proof}
	This is an immediate consequence of the equivalence
	\begin{equation*}
		\Map_\CAT(\Tw(\sC), \sA) \simeq \displaystyle \lim_{([n], x) \in \widehat{\sC}} \Map_\CAT(\bSigma^n, \sA),
	\end{equation*}
	which is natural in $\sA$.
\end{proof}

We conclude by showing that the category $\sC$ can be recovered from its category of twisted arrows.

\begin{prp}
	For any $\sC \in \Cat$, the unit map $\eta : \sC \to \Cospan(\Tw(\sC))$ is fully faithful and its essential image is spanned by the objects of the form $\lrfloor{\id(x)}$.
\end{prp}

\begin{proof}
	By carefully chasing the equivalence at the end of \Cref{thm:adjunction} we see that $\eta$ is given by $x \mapsto \lrfloor{\id(x)}$ on objects and by
	\begin{equation*}
		(f : x \to y) \quad \mapsto \quad
		\begin{tikzcd}
			\lrfloor{\id(x)} \ar[dr, "{[f; \, \id(x); \, \id(x)]}"'] & & \lrfloor{\id(y)} \ar[dl, "{[\id(y); \, \id(y) ; \,f]}"] \\
			& \lrfloor{f} &
		\end{tikzcd}
	\end{equation*}
	on morphisms. Now note that that
	\begin{equation*}
		\Mor(\Cospan(\Tw(\sC))) \simeq \Map_\CAT(\bSigma^1, \Tw(\sC)) \simeq L_{\Tw(\sC)} \utimes{\Tw(\sC)^\simeq} R_{\Tw(\sC)};
	\end{equation*}
	given that $L_{\Tw(\sC)}$ and $R_{\Tw(\sC)}$ are the subspaces of morphisms of $\Tw(\sC)$ of the form $[b;f;\id(x)]$ and $[\id(y);g;c]$, we see that $\Mor(\Cospan(\Tw(\sC)))$ is equivalent the space of quadruples $(b, f, g, c)$ of morphisms in $\sC$ equipped with an equivalence $b \circ f \simeq g \circ c$. Therefore
	\begin{equation*}
		\Map_{\Cospan(\Tw(\sC))}(\lrfloor{\id(x)}, \lrfloor{\id(y)}) \simeq \{ (b, \id(x), \id(y), c) \mid b \circ \id(x) \simeq \id(y) \circ c \} \simeq \Map_\sC(x,y),
	\end{equation*}
	which proves that $\eta$ is fully faithful. The claim about the essential image is clear from the action of $\eta$ on objects.
\end{proof}

\end{document}